\documentclass[11pt,a4paper]{amsart}
\usepackage[T1]{fontenc}
\usepackage{lmodern}
\usepackage[hmargin=24mm,vmargin=21mm]{geometry}
\usepackage{amsmath,amssymb,amsthm,microtype}
\microtypesetup{expansion=false}

\usepackage{xcolor}
\definecolor{linkblue}{RGB}{24,57,89}
\usepackage[colorlinks=true,linkcolor=linkblue,citecolor=linkblue,urlcolor=linkblue,bookmarksnumbered=true]{hyperref}
\hypersetup{pdftitle={Connes--St{\o}rmer relative entropy for pairs of subfactors},
  pdfauthor={Keshab Chandra Bakshi},
  pdfsubject={Relative entropy, the probabilistic constant and intermediate subfactors}}

\newtheorem{theorem}{Theorem}[section]
\newtheorem{proposition}[theorem]{Proposition}
\newtheorem{lemma}[theorem]{Lemma}
\newtheorem{corollary}[theorem]{Corollary}
\theoremstyle{definition}
\newtheorem{definition}[theorem]{Definition}
\newtheorem{example}[theorem]{Example}
\theoremstyle{remark}
\newtheorem{remark}[theorem]{Remark}
\numberwithin{equation}{section}
\newcommand{\C}{\mathbb C}
\newcommand{\one}{\mathbf1}
\newcommand{\XX}{\mathcal X}
\newcommand{\Dt}[2]{D_\tau(#1\Vert #2)}
\allowdisplaybreaks[2]

\title[Relative entropy for pairs of subfactors]{Connes--St{\o}rmer relative entropy for pairs of subfactors}
\author{Keshab Chandra Bakshi}
\address{Department of Mathematics and Statistics, Indian Institute of Technology Kanpur, India}
\date{December 6, 2026}
\subjclass[2020]{46L37, 46L55}
\keywords{Connes--St{\o}rmer relative entropy, intermediate subfactor, Pimsner--Popa constant, commuting square, angle between subfactors}

\begin{document}
\begin{abstract}
For unital von Neumann subalgebras $P,Q$ of a finite tracial von
Neumann algebra, we prove the inequality
$H(P\mid Q)\leq-\log\lambda(P,Q)$ for the Connes--St{\o}rmer relative
entropy and the Pimsner--Popa constant. A pointwise estimate closes a
gap in the author's earlier proof. For intermediate subfactors of an
irreducible finite-index inclusion $N\subset M$ of $\mathrm{II}_1$
factors with separable preduals, equality holds and the full and
restricted entropies coincide. $H(P|Q)= H(Q|P)$ 
if and only if $[P:N]=[Q:N]$. When both lower indices are less than
four, we determine the possible entropy values and their relation to
the interior angle. For irreducible inclusions of arbitrary index, unitary
regularity of either lower inclusion forces the conditional
expectations to commute.
\end{abstract}
\maketitle

\section{Introduction and main results}

For an irreducible inclusion $N\subset M$ of $\mathrm{II}_1$ factors,
Pimsner and Popa \cite[Corollary~4.6]{PP} identified the
Connes--St{\o}rmer relative entropy \cite{CS} with the logarithm of
the Jones index \cite{Jones},
\[
                         H(M\mid N)=\log[M:N].
\]
For two intermediate subfactors $P$ and $Q$, the role of the index
is played by the reciprocal of the Pimsner--Popa constant
\[
 \lambda(P,Q)=\sup\{c\geq0:E_Q(y)\geq cy\text{ for all }y\in P_+\},
\]
where $E_Q$ is the trace-preserving conditional expectation onto $Q$.

There are two natural choices of partitions in the definition of
relative entropy. The Connes--St{\o}rmer entropy $H(P\mid Q)$ uses
positive partitions of the identity in $M$, while Choda's restricted
entropy $h(P\mid Q)$ uses only those in $P$ \cite{Choda,ChodaPairs}.
Thus $h(P\mid Q)\leq H(P\mid Q)$. The following theorem shows that
the larger class of partitions gives the same supremum under the
usual irreducibility and finite-index hypotheses.

\begin{theorem}\label{thm:main}
Let $N\subset M$ be an irreducible finite-index inclusion of
$\mathrm{II}_1$ factors with separable preduals. For any intermediate
subfactors $P,Q$,
\begin{equation}\label{eq:main}
             h(P\mid Q)=H(P\mid Q)=-\log\lambda(P,Q).
\end{equation}
\end{theorem}

The identity for $H$ was stated in \cite[Theorem~4.3]{Bakshi}.
The lower bound follows from the second part of the proof of that
theorem. As Bakshi and Guin observed in
\cite[Proposition~2.19]{BG}, the partitions constructed there
belong to $P$ and therefore give the stronger estimate
\[
                 h(P\mid Q)\geq-\log\lambda(P,Q).
\]
Together with \cite[Proposition~2.18]{BG}, this yields equality
for the restricted entropy. Bakshi and Guin also identified a gap
in the proof of the upper bound for $H$: an estimate for a sum
evaluated at a common partition does not give an upper bound for
the sum of the two separate suprema. Section~\ref{subsec:gap}
explains this point.

We prove the upper bound for arbitrary unital von Neumann subalgebras
$P,Q$ of a finite tracial von Neumann algebra $(M,\tau)$. The key
is to estimate the contribution of each partition element before
taking a supremum. For positive invertible $x\in M$, put
$a=E_Px$, $b=E_Qx$ and $s=E_Qa$. If $\lambda(P,Q)>0$, then
$s\geq\lambda(P,Q)a$. Applying the operator monotonicity of the
logarithm and pairing with $x$ gives
\[
 \tau(\eta(b))-\tau(\eta(a))+D_\tau(b\Vert s)
 \leq-\tau(x)\log\lambda(P,Q),
\]
where $\eta(t)=-t\log t$ and $D_\tau(b\Vert s)=\tau(b(\log b-\log s))$.
Since $\tau(b)=\tau(s)$, Klein's inequality gives $D_\tau(b\Vert s)\geq0$.
Approximation at zero and summation over any one partition yield
$H(P\mid Q)\leq-\log\lambda(P,Q)$.

We recover the lower bound from the following variational formula for $h$.
If $A\subseteq P\cap Q$ and $A'\cap P=\C\one$, then
\[
 h(P\mid Q)=\sup_{\substack{x\in P_+\\ \tau(x)=1}}
             \bigl\{\tau(\eta(E_Qx))-\tau(\eta(x))\bigr\}.
\]
The proof in Section~\ref{sec:averaging} uses unitary averaging in
$A$ to construct a partition from a single positive element of $P$.
Taking $A=N$ and a suitable scalar multiple of a Jones projection
from the downward basic construction gives the lower bound in
Section~\ref{sec:lower}.

Under the hypotheses of Theorem~\ref{thm:main}, subtracting the two
trace formulas of \cite[Corollary~4.4]{Bakshi} eliminates the common
term involving the Jones projections $e_P$ and $e_Q$. Thus, by
Corollary~\ref{cor:overlap},
\[
 H(P\mid Q)-H(Q\mid P)=\log\frac{[P:N]}{[Q:N]}.
\]
In particular,
\[
 [P:N]=[Q:N]
 \quad\Longleftrightarrow\quad H(P\mid Q)=H(Q\mid P)
 \quad\Longleftrightarrow\quad h(P\mid Q)=h(Q\mid P).
\]
When the common index is $d>1$, the interior angle
$\alpha_M^N(P,Q)$ of \cite{BDLR} determines the common entropy by
\[
 H(P\mid Q)=H(Q\mid P)
   =\log\frac{d}{1+(d-1)\cos\alpha_M^N(P,Q)}.
\]
Section~\ref{sec:angles} gives the corresponding formulas for
unequal indices and for the exterior angle.

If either $N\subseteq P$ or $N\subseteq Q$ is regular, then
\[
                   E_PE_Q=E_QE_P=E_{P\cap Q}.
\]
In this case $H(P\mid Q)=\log[P:P\cap Q]$ and
$H(Q\mid P)=\log[Q:P\cap Q]$. Theorem~\ref{thm:regular} proves
these assertions for irreducible inclusions of arbitrary index.

Bakshi and Guin obtained the following alternative for $h$ in the
longer version of \cite{BG}. Theorem~\ref{thm:main} extends it to $H$.

\begin{theorem}\label{thm:small}
Under the hypotheses of Theorem~\ref{thm:main}, suppose that
$[P:N]<4$ and $[Q:N]<4$.
\begin{enumerate}
\item If $E_PE_Q=E_QE_P$, then
\begin{equation}\label{eq:firstbranch}
 H(P\mid Q)=\log[P:P\cap Q],\qquad H(Q\mid P)=\log[Q:P\cap Q].
\end{equation}
Each value has the form $\log(4\cos^2(\pi/r))$ for an integer $r\geq3$.
\item If $E_PE_Q\ne E_QE_P$, then $P\cap Q=N$ and, for some
integer $k\geq3$,
\begin{equation}\label{eq:secondbranch}
 \begin{aligned}
 {}[P:N]=[Q:N]&=d=4\cos^2\!\left(\frac{\pi}{2k}\right),\\
 H(P\mid Q)=H(Q\mid P)&=\log(d-1).
 \end{aligned}
\end{equation}
Every such value occurs.
\end{enumerate}
Both assertions hold with $h$ in place of $H$.
\end{theorem}

The proof in Section~\ref{sec:rigidity} uses Grossman's description
of the Sano--Watatani angle
\cite[Theorem~4.1.3 and Corollary~5.2.5]{Grossman}.
For the interior angle $\alpha=\alpha_M^N(P,Q)$, the entropy
formula above gives, in the noncommuting case,
\[
 \cos\alpha=\frac{1}{(d-1)^2},\qquad
 H(P\mid Q)=H(Q\mid P)=-\tfrac12\log(\cos\alpha).
\]
As the lower indices vary below four, the only accumulation points
of the entropy values are $\log 3$ and $\log 4$. The noncommuting
values increase to $\log 3$, which is attained in the commuting
case (Corollary~\ref{cor:small-values}).

The paper is organized as follows. Section~\ref{sec:definitions}
fixes the notation and trace conventions.
Section~\ref{sec:upper} proves the upper bound for the full entropy
and explains the gap in the earlier argument.
Section~\ref{sec:averaging} establishes the variational formula
for the restricted entropy, which is used in
Section~\ref{sec:lower} to recover the lower bound and complete
the proof of Theorem~\ref{thm:main}.
Section~\ref{sec:angles} relates the directional entropies to
the trace overlap and the interior and exterior angles.
Section~\ref{sec:regular} treats regular lower inclusions.
Finally, Section~\ref{sec:rigidity} proves
Theorem~\ref{thm:small} and describes the resulting entropy
values and interior angles.

\section{Definitions and trace conventions}\label{sec:definitions}

Throughout, $(M,\tau)$ is a finite von Neumann algebra with a faithful normal tracial state, normalized by $\tau(\one)=1$. All subalgebras contain the identity of $M$, and all logarithms are natural. Put
\[
 \eta(t)=-t\log t\quad(t>0),\qquad \eta(0)=0.
\]
Continuity at zero makes $\eta(x)$ well defined by continuous functional calculus for every $x\in M_+$. We write $\|x\|_2=\tau(x^*x)^{1/2}$. By a \emph{positive invertible} element we mean $x\ge\varepsilon\one$ for some $\varepsilon>0$; its logarithm belongs to $M$.

For a unital von Neumann subalgebra $A\subset M$, let $E_A$ denote the normal $\tau$-preserving conditional expectation. Trace preservation and bimodularity give
\begin{equation}\label{eq:pairing}
 \tau(xd)=\tau(E_A(xd))=\tau(E_A(x)d)
 \qquad(x\in M,\ d\in A).
\end{equation}

\begin{definition}\label{def:entropy}
A finite positive partition of the identity is a family $\XX=(x_1,\ldots,x_k)$ with $x_i\in M_+$ and $\sum_i x_i=\one$. Set
\[
 G_{P,Q}(\XX)=\sum_i\bigl[\tau(\eta(E_Qx_i))-\tau(\eta(E_Px_i))\bigr].
\]
The full and restricted relative entropies are
\begin{align*}
 H(P\mid Q)&=\sup_{\XX\text{ a positive partition in }M}G_{P,Q}(\XX),\\
 h(P\mid Q)&=\sup_{\XX\text{ a positive partition in }P}G_{P,Q}(\XX).
\end{align*}
For a partition in $P$, the second entropy term is $\tau(\eta(x_i))$.
\end{definition}

For the full entropy we use the tracial definition of \cite{CS,PP}, and for the restricted entropy Choda's definition \cite{Choda}. For both partition formulas see also \cite[Definitions~2.15 and~2.17]{BG}. The one-piece partition gives zero, and the restricted class is contained in the full class. Thus
\begin{equation}\label{eq:hH}
 0\le h(P\mid Q)\le H(P\mid Q).
\end{equation}

\begin{definition}\label{def:lambda}
Following \cite[Definition~2.12]{BG}, we define the Pimsner--Popa constant of the ordered pair $(P,Q)$ by
\begin{equation}\label{eq:lambda}
 \lambda(P,Q)=\sup\{c\ge0:E_Q(y)\ge cy\text{ for every }y\in P_+\}.
\end{equation}
We use the convention $-\log0=+\infty$.
\end{definition}

Testing on $\one$ gives $0\le\lambda(P,Q)\le1$. Norm closedness of the positive cone shows that the supremum is attained.

\section{A pointwise upper bound}\label{sec:upper}

We use the tracial form of Klein's inequality for convex functions. For completeness, we include a proof using the joint spectral measure of left and right multiplication operators. For the matrix formulation see \cite{Carlen}; for related trace inequalities in von Neumann algebras see \cite{HK}.

\begin{lemma}[Klein's inequality]\label{lem:klein}
Let $b,s\in M_{\mathrm{sa}}$, and let $f$ be a continuously differentiable convex function on an open interval containing $\sigma(b)\cup\sigma(s)$. Then
\begin{equation}\label{eq:general-klein}
 \tau\bigl(f(b)-f(s)-(b-s)f'(s)\bigr)\ge0.
\end{equation}
If $f$ is strictly convex, equality holds if and only if $b=s$.
\end{lemma}

\begin{proof}
Left multiplication $L_b$ and right multiplication $R_s$ on $L^2(M,\tau)$ are bounded self-adjoint operators and commute by associativity. Let $E$ be their joint projection-valued spectral measure and define the scalar probability measure $\mu$ by
\[
 \mu(B)=\langle E(B)\widehat{\one},\widehat{\one}\rangle.
\]
With the convention $\langle\widehat{x},\widehat{y}\rangle=\tau(y^*x)$, functional calculus gives
\begin{equation}\label{eq:joint-moment}
 \int g(u)h(v)\,d\mu(u,v)
 =\langle g(L_b)h(R_s)\widehat{\one},\widehat{\one}\rangle
 =\tau(g(b)h(s))
\end{equation}
for continuous functions $g,h$ on the corresponding spectra. By scalar convexity,
\[
 f(u)-f(v)-(u-v)f'(v)\ge0.
\]
Integrating against $\mu$ and using \eqref{eq:joint-moment} proves \eqref{eq:general-klein}. If $f$ is strictly convex, equality forces $\mu$ to be concentrated on the diagonal. Consequently,
\[
 \|b-s\|_2^2=\int(u-v)^2\,d\mu(u,v)=0.
\]
Faithfulness of $\tau$ gives $b=s$. The converse is immediate.
\end{proof}

\begin{corollary}\label{cor:klein}
For positive invertible $b,s\in M$,
\begin{equation}\label{eq:klein}
 \Dt{b}{s}:=\tau(b\log b-b\log s)\ge\tau(b)-\tau(s).
\end{equation}
In particular, if $\tau(b)=\tau(s)$, then $\Dt{b}{s}\ge0$, with equality if and only if $b=s$.
\end{corollary}
\begin{proof}
Apply Lemma~\ref{lem:klein} to $f(t)=t\log t$ on $(0,\infty)$, using $f'(t)=1+\log t$ and strict convexity.
\end{proof}

\begin{proposition}\label{prop:pointwise}
Suppose $\lambda=\lambda(P,Q)>0$, and put $U=-\log\lambda$. For a positive invertible $x\in M$, set
\begin{equation}\label{eq:outputs}
 a=E_Px,\qquad b=E_Qx,\qquad s=E_QE_Px.
\end{equation}
Then
\begin{equation}\label{eq:deficit}
 \tau(\eta(b))-\tau(\eta(a))+\Dt{b}{s}\le U\tau(x).
\end{equation}
Consequently, for every $x\in M_+$,
\begin{equation}\label{eq:pointwise}
 \tau(\eta(E_Qx))-\tau(\eta(E_Px))
 \le-\tau(x)\log\lambda.
\end{equation}
\end{proposition}

\begin{proof}
Choose $\varepsilon>0$ such that $x\ge\varepsilon\one$. Positivity and unitality of the expectations give $a,b,s\ge\varepsilon\one$. Since $a\in P_+$, admissibility of $\lambda$ gives $s=E_Q(a)\ge\lambda a$. Operator monotonicity of the logarithm therefore yields
\begin{equation}\label{eq:log-domination}
 \log s\ge\log(\lambda a)=\log a+(\log\lambda)\one.
\end{equation}
For completeness, this monotonicity follows from the integral representation
\[
 \log t=\int_0^\infty
 \left(\frac1{1+r}-\frac1{t+r}\right)\,dr
 \qquad(t>0),
\]
by functional calculus and order reversal of inversion on positive invertible operators.

The functional $c\mapsto\tau(xc)$ is positive, since $\tau(xc)=\tau(x^{1/2}cx^{1/2})\ge0$ for $c\ge0$. Also, $\log a\in P$ and $\log s\in Q$. Pairing \eqref{eq:log-domination} with $x$ and using \eqref{eq:pairing} gives
\begin{align*}
 \tau(a\log a)
 &=\tau(x\log a)\\
 &\le\tau(x\log s)-(\log\lambda)\tau(x)\\
 &=\tau(b\log s)-(\log\lambda)\tau(x).
\end{align*}
Subtracting $\tau(b\log b)$ and rearranging proves \eqref{eq:deficit}. Trace preservation gives $\tau(b)=\tau(s)$, so Corollary~\ref{cor:klein} makes the divergence term nonnegative and proves \eqref{eq:pointwise} for invertible $x$.

For arbitrary $x\ge0$, apply the latter inequality to $x+\varepsilon\one$. The corresponding expectations are $E_Qx+\varepsilon\one$ and $E_Px+\varepsilon\one$. As $\varepsilon\downarrow0$, continuity of $\eta$ on a common compact spectral interval gives norm convergence of both functional-calculus expressions. The right side converges to $-\tau(x)\log\lambda$, proving \eqref{eq:pointwise} in full generality.
\end{proof}

\begin{theorem}\label{thm:universal}
For any two unital von Neumann subalgebras $P,Q\subset M$,
\begin{equation}\label{eq:universal}
 H(P\mid Q)\le-\log\lambda(P,Q).
\end{equation}
\end{theorem}

\begin{proof}
If $\lambda(P,Q)>0$, sum \eqref{eq:pointwise} over a positive partition $\XX=(x_i)$ in $M$. Since $\sum_i\tau(x_i)=1$, the sum is at most $-\log\lambda(P,Q)$. Taking the supremum over all ambient positive partitions proves \eqref{eq:universal}. If $\lambda(P,Q)=0$, its right side is $+\infty$.
\end{proof}

\begin{remark}\label{rem:repair}
The element $s=E_QE_Px$ satisfies the domination inequality, whereas $b=E_Qx$ appears in the entropy sum. Trace pairing transfers the comparison between $\log a$ and $\log s$ to an inequality involving $b$; Klein's inequality controls the resulting term $\Dt{b}{s}$. Thus \eqref{eq:deficit} bounds each original partition piece without replacing it by its expectation onto $P$.
\end{remark}

\subsection{The supremum in the original proof}\label{subsec:gap}

The gap occurs on p.~3909 of \cite{Bakshi}, in the proof of Theorem~4.3,
immediately before (4.4). Interchanging $P$ and $Q$ in that proof to match our notation, put
\begin{align*}
 A_{\XX}&=\sum_i\bigl[\tau(\eta(x_i))-\tau(\eta(E_Qx_i))\bigr],\\
 B_{\XX}&=\sum_i\bigl[\tau(\eta(E_Qx_i))-\tau(\eta(E_Px_i))\bigr].
\end{align*}
The estimate obtained before taking suprema gives
\[
 A_{\XX}+B_{\XX}\le-\log\lambda(P,Q)
\]
for each ambient partition $\XX$. It does not imply the asserted bound on the sum of the two separate suprema. Indeed, the general relation is
\[
 \sup_{\XX}(A_{\XX}+B_{\XX})
 \le \sup_{\XX}A_{\XX}+\sup_{\XX}B_{\XX}.
\]
Although $\sup_{\XX}A_{\XX}=H(Q\mid M)=0$, the term $A_{\XX}$ need not vanish on partitions approaching the supremum of $B_{\XX}$. The pointwise argument above supplies the needed upper bound on $B_{\XX}$ itself.

For the restricted entropy, the upper bound is due to Okayasu
\cite{Okayasu}. As observed in \cite[Proposition~2.19]{BG}, the
partitions in the second part of the proof of \cite[Theorem~4.3]{Bakshi}
belong to the first algebra and hence give the lower bound for $h$.
Section~\ref{sec:averaging} gives a normalized version of the averaging argument.

\subsection{Commuting expectations}\label{subsec:commuting}

We record the entropy reduction for a commuting square. The full-entropy identity is due to Watatani and Wierzbicki \cite{WW}. For its relation to the restricted entropy, see \cite{ChodaPairs}. The subscript in $H_B$ indicates the algebra containing the partitions.

\begin{lemma}\label{lem:commuting-reduction}
Suppose that $E_PE_Q=E_QE_P=E_{P\cap Q}$. Then
\begin{align*}
 H_M(P\mid Q)&=h(P\mid Q)=H_P(P\mid P\cap Q),\\
 H_M(Q\mid P)&=h(Q\mid P)=H_Q(Q\mid P\cap Q).
\end{align*}
\end{lemma}
\begin{proof}
For an ambient positive partition $(x_i)$, put $y_i=E_Px_i$. Then $(y_i)$ is a positive partition in $P$. Since $E_{P\cap Q}E_Q=E_{P\cap Q}=E_{P\cap Q}E_P$, trace Jensen for $\eta$ gives
\[
 \tau\bigl(\eta(E_Qx_i)\bigr)
 \leq \tau\bigl(\eta(E_{P\cap Q}E_Qx_i)\bigr)
 =\tau\bigl(\eta(E_{P\cap Q}y_i)\bigr).
\]
Subtract $\tau(\eta(y_i))$ and sum. This gives $H_M(P\mid Q)\leq H_P(P\mid P\cap Q)$. On $P$ the commuting-square identity gives $E_Q|_P=E_{P\cap Q}|_P$. Hence a partition in $P$ has the same sum for $h(P\mid Q)$ and $H_P(P\mid P\cap Q)$. Taking the two suprema and applying \eqref{eq:hH} gives the first line. Exchanging $P$ and $Q$ gives the second.
\end{proof}

\section{Averaging and a variational formula}\label{sec:averaging}

For $x\in P_+$, write
\begin{equation}\label{eq:F}
 F(x)=\tau(\eta(E_Qx))-\tau(\eta(x)).
\end{equation}
Thus $h(P\mid Q)$ is the supremum of $\sum_i F(x_i)$ over positive partitions in $P$.

\begin{lemma}\label{lem:F}
The function $F$ is nonnegative and positively homogeneous.
Moreover,
\[
 F(uxu^*)=F(x),
 \qquad u\in\mathcal U(P\cap Q),\quad x\in P_+.
\]
For every $K>0$, the restriction of $F$ to
\[
 \mathcal C_K
 =\{x\in P:0\leq x\leq K\one\}
\]
is uniformly continuous with respect to the $L^2$-norm.
\end{lemma}

\begin{proof}
Jensen's inequality for the operator concave function $\eta$ gives
$\eta(E_Qx)\ge E_Q(\eta(x))$, whence $F(x)\ge0$. For $c>0$ the terms
involving $\log c$ in $\eta(cx)=c\eta(x)-c(\log c)x$ cancel under the
trace. Thus $F(cx)=cF(x)$, also for $c=0$. Invariance follows from
$E_Q(uxu^*)=uE_Q(x)u^*$ and traciality.

For $0\le x,y\le K\one$ in $M$, telescoping gives
$\|x^j-y^j\|_2\le jK^{j-1}\|x-y\|_2$ for $j\ge1$.
Choose a polynomial $r(t)=\sum_j a_jt^j$ approximating $\eta$ within
$\varepsilon$ on $[0,K]$. Then
\[
 |\tau(\eta(x))-\tau(\eta(y))|
 \le 2\varepsilon+\Bigl(\sum_{j\ge1}j|a_j|K^{j-1}\Bigr)\|x-y\|_2.
\]
The same bound holds with $E_Qx,E_Qy$ on the left, since $E_Q$
preserves the order interval and is contractive in $L^2$.
As $\varepsilon$ was arbitrary, the assertion follows.
\end{proof}

\begin{theorem}[A variational formula]\label{thm:variational}
Suppose a unital von Neumann subalgebra $A\subset P\cap Q$ satisfies $A'\cap P=\C\one$. Then
\begin{equation}\label{eq:variational}
 h(P\mid Q)
 =\sup_{0\ne x\in P_+}\frac{F(x)}{\tau(x)}
 =\sup_{\substack{x\in P_+\\\tau(x)=1}}F(x).
\end{equation}
\end{theorem}

\begin{proof}
Fix $0\ne x\in P_+$ and put $t=\tau(x)>0$. We first show that $t\one$ lies in the $L^2$-closed convex hull $\mathcal C$ of
\[
 \{uxu^*:u\in\mathcal U(A)\}.
\]
The closed convex set $\mathcal C$ has a unique element $v$ of least $L^2$-norm. Conjugation by a unitary in $A$ preserves $\mathcal C$ and this norm, so $v$ is fixed by every such conjugation. Moreover,
\[
 \mathcal C\subset\{z\in P:0\le z\le\|x\|\one\}.
\]
Indeed, this order interval is $L^2$-closed: a uniformly bounded $L^2$-convergent family has its limit in the same order interval, as follows by taking an ultraweakly convergent subnet and identifying its limit by trace pairings. Hence $v\in A'\cap P=\C\one$. Since the trace is $L^2$-continuous and equals $t$ throughout $\mathcal C$, we have $v=t\one$.

Approximating finite convex coefficients by rational numbers and repeating unitaries gives finite families $u_{k,1},\ldots,u_{k,n_k}\in\mathcal U(A)$ for which
\begin{equation}\label{eq:orbit-averages}
 q_{k,i}=u_{k,i}xu_{k,i}^*,\qquad
 y_k=\frac1{n_kt}\sum_{i=1}^{n_k}q_{k,i},\qquad
 \|y_k-\one\|_2\longrightarrow0.
\end{equation}
These averages satisfy $0\le y_k\le(\|x\|/t)\one$.

Fix $\delta>0$ and set
\begin{equation}\label{eq:normalized-pieces}
 a_k=(y_k+\delta\one)^{-1/2},\qquad
 z_{k,i}=\frac1{n_kt}a_kq_{k,i}a_k
 \quad(1\le i\le n_k).
\end{equation}
All these elements belong to $P$, and
\[
 \sum_{i=1}^{n_k}z_{k,i}
 =a_ky_ka_k=y_k(y_k+\delta\one)^{-1}\le\one.
\]
Adjoining
$z_{k,0}=\one-\sum_{i=1}^{n_k}z_{k,i}$
therefore gives a positive partition of the identity in $P$.

Put $c=(1+\delta)^{-1/2}$. The function $r\mapsto(r+\delta)^{-1/2}$ is Lipschitz on $[0,\|x\|/t]$, an interval containing $1$. Functional calculus against the scalar $\one$ gives
\[
 \|a_k-c\one\|_2
 \le \tfrac12\delta^{-3/2}\|y_k-\one\|_2
 \longrightarrow0.
\]
Since $\|a_k\|\le\delta^{-1/2}$ and $\|q_{k,i}\|=\|x\|$,
\begin{equation}\label{eq:uniform-error}
 \|a_kq_{k,i}a_k-c^2q_{k,i}\|_2
 \le \|x\|(\delta^{-1/2}+c)\|a_k-c\one\|_2
\end{equation}
uniformly in $i$. Both positive operators on the left are bounded in operator norm by a constant depending only on $x$ and $\delta$. Lemma~\ref{lem:F}, homogeneity, and invariance under $\mathcal U(A)$ imply
\[
 \epsilon_k:=
 \max_{1\le i\le n_k}
 \bigl|F(a_kq_{k,i}a_k)-c^2F(x)\bigr|
 \longrightarrow0.
\]
Because $F(z_{k,0})\ge0$,
\begin{align*}
 h(P\mid Q)
 &\ge\sum_{i=0}^{n_k}F(z_{k,i})\\
 &\ge\frac1{n_kt}\sum_{i=1}^{n_k}F(a_kq_{k,i}a_k)\\
 &\ge\frac{F(x)}{(1+\delta)t}-\frac{\epsilon_k}{t}.
\end{align*}
The last error is independent of the number $n_k$ of pieces. First let $k\to\infty$ with $\delta$ fixed and then let $\delta\downarrow0$. We obtain
\begin{equation}\label{eq:one-element-lower}
 h(P\mid Q)\ge\frac{F(x)}{\tau(x)}.
\end{equation}

Conversely, for every positive partition $(x_i)$ of $\one$ in $P$,
\[
 \sum_iF(x_i)
 =\sum_{x_i\ne0}\tau(x_i)\frac{F(x_i)}{\tau(x_i)}
 \le\sup_{0\ne x\in P_+}\frac{F(x)}{\tau(x)},
\]
since $\sum_i\tau(x_i)=1$. This proves the first equality in \eqref{eq:variational}; homogeneity proves the second. The argument also covers an infinite supremum.
\end{proof}

\begin{corollary}\label{cor:projection}
Under the hypotheses of Theorem~\ref{thm:variational}, every nonzero projection $p\in P$ satisfies
\begin{equation}\label{eq:projection-lower}
 h(P\mid Q)\ge\frac{\tau(\eta(E_Qp))}{\tau(p)}.
\end{equation}
\end{corollary}
\begin{proof}
Use \eqref{eq:one-element-lower} and $\eta(p)=0$.
\end{proof}

\begin{remark}\label{rem:averaging}
The unitary-averaging principle is the one used in \cite[Lemma~4.2]{PP} and in the proof of \cite[Theorem~4.3]{Bakshi}. Equations~\eqref{eq:normalized-pieces}--\eqref{eq:uniform-error} give the partition and entropy estimates directly by inverse-square-root normalization. The common irreducibility assumption $A'\cap P=\C\one$ is used to obtain the scalar average in \eqref{eq:orbit-averages}.

The last supremum in \eqref{eq:variational} is unchanged if $x$ is required to be positive invertible: replace a trace-one $x$ by $(x+\varepsilon\one)/(1+\varepsilon)$ and use Lemma~\ref{lem:F}. By \eqref{eq:pairing} with $d=\log(E_Qx)$, it also equals
\[
 \sup_{\substack{x\in P_+\ {\rm invertible}\\\tau(x)=1}}
 \Dt{x}{E_Qx}.
\]
This expression uses only bounded logarithms.
\end{remark}

\section{The subfactor lower bound and equality}\label{sec:lower}

We now assume the hypotheses of Theorem~\ref{thm:main}. We isolate
the projection calculation from the proof of \cite[Lemma~4.2]{Bakshi},
which is independent of the entropy upper bound.

\begin{lemma}\label{lem:jones-input}
There exist nonzero projections $p\in P$ and $f\in Q$ such that
\begin{equation}\label{eq:jones-input}
 \tau(p)=[P:N]^{-1},\qquad E_Qp=\lambda(P,Q)f.
\end{equation}
Consequently,
\begin{equation}\label{eq:jones-entropy}
 \tau(\eta(E_Qp))=-\tau(p)\log\lambda(P,Q).
\end{equation}
\end{lemma}

\begin{proof}
Take a compatible downward basic construction
$(N_{-1},Q_{-1},P_{-1},N)$ for $(N,P,Q,M)$ as in
\cite[Notation~2.1(3)]{Bakshi}. In the basic construction
$P_{-1}\subset N\subset P$, the Jones projection
$p=e^{\,N}_{P_{-1}}$ has trace $[P:N]^{-1}$. Let
$A=p(P_{-1},Q_{-1})$ be the positive auxiliary operator of the
downward quadruple in the notation of \cite{Bakshi}.
By \cite[Remark~2.6]{Bakshi},
\[
 A=[Q_{-1}:N_{-1}]\,E_Q(p)=[M:Q]\,E_Q(p).
\]
Let $\tau_1$ be the normalized trace on $\langle M,e_N\rangle$ and
write $e_P,e_Q$ for the projections onto $L^2(P),L^2(Q)$.
The calculation in \cite[p.~3908, proof of Lemma~4.2]{Bakshi},
with $P$ and $Q$ interchanged, gives
\[
 A=[M:P][M:Q]\,\tau_1(e_Pe_Q)\,f,\qquad f=\operatorname{supp}(A).
\]
The first identity shows that $f\in Q$, and $f\ne0$ since
$\tau(E_Qp)=\tau(p)>0$. Dividing the second identity by $[M:Q]$
and using \cite[Theorem~3.3]{Bakshi} gives
\[
 E_Qp=[M:P]\,\tau_1(e_Pe_Q)f=\lambda(P,Q)f .
\]
Finally $\lambda(P,Q)\tau(f)=\tau(p)$, so
$\tau(\eta(E_Qp))=-\tau(p)\log\lambda(P,Q)$.
\end{proof}

We now recover the lower bound of \cite[Proposition~2.19]{BG}
from the variational formula.

\begin{proposition}\label{prop:pams}
Under the hypotheses of Theorem~\ref{thm:main},
\begin{equation}\label{eq:lower}
 h(P\mid Q)\ge-\log\lambda(P,Q).
\end{equation}
\end{proposition}

\begin{proof}
Take $A=N$. Since $N'\cap P\subset N'\cap M=\C\one$, the hypotheses of Corollary~\ref{cor:projection} hold. Apply it to the projection in Lemma~\ref{lem:jones-input}:
\[
 h(P\mid Q)
 \ge\frac{\tau(\eta(E_Qp))}{\tau(p)}
 =-\log\lambda(P,Q).
\]
\end{proof}

\begin{proof}[Proof of Theorem~\ref{thm:main}]
Since $[M:Q]<\infty$, the Pimsner--Popa inequality \cite{PP} gives
\[
 E_Q(x)\ge[M:Q]^{-1}x\qquad(x\in M_+).
\]
In particular, $\lambda(P,Q)\ge[M:Q]^{-1}>0$. Proposition~\ref{prop:pams}, inclusion of the partition classes, and Theorem~\ref{thm:universal} now give
\[
 -\log\lambda(P,Q)
 \le h(P\mid Q)
 \le H(P\mid Q)
 \le-\log\lambda(P,Q).
\]
All quantities in this chain are equal.
\end{proof}

\begin{corollary}\label{cor:index}
Under the hypotheses of Theorem~\ref{thm:main},
\[
 0\le H(P\mid Q)\le\log[M:Q].
\]
\end{corollary}
\begin{proof}
Use $\lambda(P,Q)\ge[M:Q]^{-1}$, Theorem~\ref{thm:main}, and nonnegativity of $H(P\mid Q)$.
\end{proof}

The scalar-commutant assumption in the averaging formula concerns $A'\cap P$. For Theorem~\ref{thm:main}, irreducibility of $N\subset M$ also supplies the Jones-projection calculation of Lemma~\ref{lem:jones-input}. Throughout this finite-index argument $P\cap Q$ may properly contain $N$ and $P\vee Q$ may be a proper subfactor of $M$.

\section{The trace overlap and the two directional entropies}\label{sec:angles}

Assume the hypotheses of Theorem~\ref{thm:main}. Write $M_1=\langle M,e_N\rangle$ for the basic construction with normalized trace $\tau_1$. For an intermediate factor $A$, let $e_A\in M_1$ be the orthogonal projection of $L^2(M)$ onto $L^2(A)$. Recall that
\[
 \tau_1(e_N)=\frac{1}{[M:N]},\qquad
 \tau_1(e_P)=\frac{[P:N]}{[M:N]},\qquad
 \tau_1(e_Q)=\frac{[Q:N]}{[M:N]}.
\]
The number $\tau_1(e_Pe_Q)=\tau_1(e_Pe_Qe_P)$ is positive since $e_Pe_Qe_P\ge e_N$.

\begin{corollary}\label{cor:overlap}
With the above notation,
\begin{align}
 h(P\mid Q)=H(P\mid Q)&=\log\frac{\tau_1(e_P)}{\tau_1(e_Pe_Q)}
 =\log\frac{[P:N]}{[M:N]\tau_1(e_Pe_Q)},\label{eq:overlap-p}\\
 h(Q\mid P)=H(Q\mid P)&=\log\frac{\tau_1(e_Q)}{\tau_1(e_Pe_Q)}
 =\log\frac{[Q:N]}{[M:N]\tau_1(e_Pe_Q)}.\label{eq:overlap-q}
\end{align}
In particular,
\begin{equation}\label{eq:directional-difference}
 H(P\mid Q)-H(Q\mid P)=\log\frac{[P:N]}{[Q:N]}.
\end{equation}
Consequently,
\[
 H(P\mid Q)=H(Q\mid P)\iff [P:N]=[Q:N].
\]
\end{corollary}
\begin{proof}
The probabilistic-constant formula of \cite[Theorem~3.3]{Bakshi} reads
\[
 \lambda(P,Q)=\frac{\tau_1(e_Pe_Q)}{\tau_1(e_P)},\qquad
 \lambda(Q,P)=\frac{\tau_1(e_Pe_Q)}{\tau_1(e_Q)}.
\]
Apply Theorem~\ref{thm:main} in each direction. Subtracting the two identities proves \eqref{eq:directional-difference}.
\end{proof}

For $[P:N],[Q:N]>1$, the interior angle $\alpha=\alpha_M^N(P,Q)$ of \cite{BDLR} is the angle between $e_P-e_N$ and $e_Q-e_N$ in $L^2(M_1,\tau_1)$. Since both are projections, their normalized inner product gives
\begin{equation}\label{eq:angle-trace}
 \cos\alpha
 =\frac{\tau_1(e_Pe_Q)-\tau_1(e_N)}
 {\sqrt{\tau_1(e_P)-\tau_1(e_N)}\sqrt{\tau_1(e_Q)-\tau_1(e_N)}}
 =\frac{[M:N]\tau_1(e_Pe_Q)-1}{\sqrt{([P:N]-1)([Q:N]-1)}}.
\end{equation}

\begin{proposition}[Entropy and the interior angle]\label{prop:entropy-angle}
If $[P:N],[Q:N]>1$, then
\begin{align}
 H(P\mid Q)&=\log[P:N]-
    \log\!\left(1+\sqrt{([P:N]-1)([Q:N]-1)}\cos\alpha\right),\label{eq:angle-p}\\
 H(Q\mid P)&=\log[Q:N]-
    \log\!\left(1+\sqrt{([P:N]-1)([Q:N]-1)}\cos\alpha\right).\label{eq:angle-q}
\end{align}
For $[P:N]=[Q:N]>1$, the common entropy determines the angle by
\begin{equation}\label{eq:inverse-angle}
 \cos\alpha=\frac{[P:N]\exp(-H(P\mid Q))-1}{[P:N]-1}.
\end{equation}
\end{proposition}
\begin{proof}
Solve \eqref{eq:angle-trace} for $[M:N]\tau_1(e_Pe_Q)$ and substitute into
\eqref{eq:overlap-p} and \eqref{eq:overlap-q}. Setting $[P:N]=[Q:N]$ and solving for $\cos\alpha$ gives \eqref{eq:inverse-angle}.
\end{proof}

\begin{remark}[Exterior angle]\label{rem:exterior}
Suppose that $[M:P],[M:Q]>1$. The exterior angle $\beta$ is the interior angle of the dual quadruple. Since $N\subset M$ is irreducible, it is extremal. The exterior-angle formula of \cite{BDLR} then gives
\[
 [M:P][M:Q]\tau_1(e_Pe_Q)=1+\sqrt{([M:P]-1)([M:Q]-1)}\cos\beta.
\]
As $\tau_1(e_P)=1/[M:P]$, this gives
\[
 H(P\mid Q)=\log[M:Q]-
 \log\!\left(1+\sqrt{([M:P]-1)([M:Q]-1)}\cos\beta\right).
\]
The reverse direction has $\log[M:P]$ in place of $\log[M:Q]$. In a parallelogram $[M:P]=[Q:N]$ and $[M:Q]=[P:N]$, so the two angle formulas give $\alpha=\beta$ whenever both angles are defined, as in \cite{BDLR}.
\end{remark}

\section{Normalizers and a regular lower inclusion}\label{sec:regular}

In this section $N\subseteq M$ is an irreducible inclusion of $\mathrm{II}_1$ factors, with arbitrary index. For an intermediate algebra $P$ put
\[
 \mathcal N_P(N)=\{u\in\mathcal U(P):uNu^*=N\}.
\]
The inclusion $N\subseteq P$ is regular if $\mathcal N_P(N)''=P$. Bakshi and Gupta studied irreducible finite-index quadrilaterals with two regular lower inclusions in \cite{BGupta}. For the entropy calculation it suffices that one lower inclusion be regular. The following observation is also implicit in the basic-construction description of normalizers in \cite{SWW}.

\begin{lemma}\label{lem:normalizer}
Let $N\subseteq Q\subseteq M$ and $u\in\mathcal N_M(N)$. Then $E_Q(u)=0$ or $u\in Q$.
\end{lemma}
\begin{proof}
Put $v=E_Q(u)$ and $\theta=\operatorname{Ad}u|_N$. For $n\in N$, bimodularity gives
\[
             vn=E_Q(un)=E_Q(\theta(n)u)=\theta(n)v.
\]
It follows that $u^*v\in N'\cap M=\C\one$. Write $v=c u$. Applying $E_Q$ again gives $c u=c^2u$, so $c\in\{0,1\}$. In the second case $u=E_Q(u)\in Q$.
\end{proof}

\begin{theorem}[One regular lower inclusion]\label{thm:regular}
Let $N\subseteq P,Q\subseteq M$, let $N'\cap M=\C\one$, and suppose that $N\subseteq P$ is regular. Then
\begin{equation}\label{eq:regular-expectation}
                     E_Q(P)=P\cap Q,\qquad E_QE_P=E_PE_Q=E_{P\cap Q}.
\end{equation}
Moreover,
\begin{align}
 H_M(P\mid Q)=h(P\mid Q)&=\log[P:P\cap Q],\label{eq:regular-p}\\
 H_M(Q\mid P)=h(Q\mid P)&=\log[Q:P\cap Q].\label{eq:regular-q}
\end{align}
The equalities use $\log\infty=+\infty$.
\end{theorem}
\begin{proof}
Lemma~\ref{lem:normalizer} shows that $E_Q$ maps each unitary in $\mathcal N_P(N)$ into $P\cap Q$. Their linear span is a unital $*$-algebra, ultraweakly dense in $P$ by regularity. Normality gives $E_Q(P)\subseteq P\cap Q$. Since $E_Q$ fixes $P\cap Q$, equality holds. The range of $E_QE_P$ therefore lies in $P\cap Q$. The tower property gives
\[
             E_QE_P=E_{P\cap Q}E_QE_P=E_{P\cap Q}.
\]
Taking adjoints on $L^2(M)$ gives $E_PE_Q=E_{P\cap Q}$.

Every intermediate algebra $B$ is a $\mathrm{II}_1$ factor since $Z(B)\subseteq N'\cap M$. Moreover $(P\cap Q)'\cap P$ and $(P\cap Q)'\cap Q$ both lie in $N'\cap M$, so both $P\cap Q \subseteq P$ and $P\cap Q \subseteq Q$ are irreducible. Apply Lemma~\ref{lem:commuting-reduction}, followed by the nested entropy formula of Pimsner and Popa \cite[Corollary~4.6]{PP}, which includes infinite index.
\end{proof}

\begin{corollary}\label{cor:regular-angle}
Under the hypotheses of Theorem~\ref{thm:regular}, suppose that $P\cap Q=N$. Then $E_PE_Q=E_N$. If $[M:N]<\infty$ and $P,Q\ne N$, the interior angle satisfies $\alpha_M^N(P,Q)=\pi/2$.
\end{corollary}
\begin{proof}
Equation~\eqref{eq:regular-expectation} gives $e_Pe_Q=e_N$ on $L^2(M)$.
Thus $\tau_1(e_Pe_Q)=\tau_1(e_N)$. As $P,Q\ne N$, the denominator
in \eqref{eq:angle-trace} is positive, and the numerator vanishes.
\end{proof}

\begin{corollary}[An index-two lower inclusion]\label{cor:index-two}
Suppose $P\cap Q=N$ and $[P:N]=2$. Under the ambient irreducibility hypothesis, the square commutes and
\[
 H_M(P\mid Q)=h(P\mid Q)=\log 2,\qquad
 H_M(Q\mid P)=h(Q\mid P)=\log[Q:N].
\]
In particular both values are $\log 2$ when $[Q:N]=2$.
\end{corollary}
\begin{proof}
Goldman's index-two theorem \cite{Goldman} supplies a normalizing unitary $u\in P$ such that $P=N+Nu$. Apply Theorem~\ref{thm:regular}.
\end{proof}

\begin{example}\label{ex:normalizer}
The scalar relative commutant hypothesis in Lemma~\ref{lem:normalizer} is essential. For a $\mathrm{II}_1$ factor $S$, take
\[
 M=M_2(\C)\,\overline\otimes\,M_2(\C)\,\overline\otimes\,S,\quad
 N=\one\otimes\one\otimes S,\quad Q=M_2(\C)\,\overline\otimes\,\C\one\,\overline\otimes\,S.
\]
The unitary $u=\one\otimes\operatorname{diag}(1,i)\otimes\one$ commutes with $N$.
Taking normalized trace in the middle tensor factor gives $E_Q(u)=\tfrac{1+i}{2}\one$, which is nonzero, although $u\notin Q$.
\end{example}

\section{Entropy rigidity below index four}\label{sec:rigidity}

We return to the hypotheses of Theorem~\ref{thm:main} and use the
basic-construction trace of Section~\ref{sec:angles}. The following
basis calculation holds at arbitrary finite index. The restriction on
the two lower indices enters only in the proof of Theorem~\ref{thm:small}.

Recall that $N\subset P$ is \emph{$2$-supertransitive} if, as an
$N$--$N$ bimodule,
\begin{equation}\label{eq:small-two-summands}
 L^2(P)=L^2(N)\oplus X_P,
\end{equation}
where $X_P$ is irreducible and inequivalent to $L^2(N)$.

\begin{proposition}\label{prop:small-basis}
Suppose $P\ne Q$, $N\subset P$ is $2$-supertransitive, and there is a
$*$-isomorphism $\varphi:P\to Q$ which fixes $N$ pointwise. Put
$d=[P:N]=[Q:N]$. Then
\begin{equation}\label{eq:small-expectations}
 \begin{aligned}
 E_P(\varphi(x))&=\frac{dE_N(x)-x}{d-1},\\
 E_Q(x)&=\frac{dE_N(x)-\varphi(x)}{d-1}
 \end{aligned}
 \qquad (x\in P),
\end{equation}
and
\begin{equation}\label{eq:small-compression}
 e_Pe_Qe_P=e_N+\frac{1}{(d-1)^2}(e_P-e_N).
\end{equation}
In particular,
\[
 \lambda(P,Q)=\lambda(Q,P)=\frac{1}{d-1},\qquad
 H(P\mid Q)=H(Q\mid P)=\log(d-1).
\]
\end{proposition}

\begin{proof}

The isomorphism $\varphi$ preserves the normalized trace and fixes $N$.
It therefore induces an $N$--$N$ bimodule unitary
$U:L^2(P)\to L^2(Q)$ fixing $L^2(N)$ pointwise. By Schur's lemma
and \eqref{eq:small-two-summands}, $e_PU$ acts as a scalar $c$ on $X_P$.
Equivalently,
\begin{equation}\label{eq:EP-phi-Schur}
 E_P(\varphi(x))=cx+(1-c)E_N(x)\qquad(x\in P).
\end{equation}

To determine $c$, choose a finite right Pimsner--Popa basis
$(v_i)$ for $P$ over $N$ \cite{PP}. We have
\[
 x=\sum_i v_i E_N(v_i^*x)=\sum_i E_N(xv_i)v_i^*,
 \qquad \sum_i v_iv_i^*=d\one.
\]
The second expansion follows by taking adjoints. The index identity
follows by applying the dual expectation to $\sum_i v_i e_N v_i^*=I$
in the basic construction on $L^2(P)$.

Set $w=\sum_i\varphi(v_i)v_i^*$. Since $\varphi$ fixes $N$, the two
expansions give, for $x\in P$,
\[
 \varphi(x)w=\sum_{i,j}\varphi(v_j)E_N(v_j^*xv_i)v_i^*
 =\sum_j\varphi(v_j)v_j^*x=wx.
\]
Thus $w\in N'\cap M=\C\one$. A nonzero scalar intertwiner would
give $\varphi(x)=x$ for all $x\in P$, contrary to $P\ne Q$.
Applying $E_P$ to $w=0$ and using \eqref{eq:EP-phi-Schur}, we obtain
\[
 0=c\sum_i v_iv_i^*+(1-c)\sum_i E_N(v_i)v_i^*
   =\bigl(1+c(d-1)\bigr)\one.
\]
Hence $c=-1/(d-1)$. This proves the first identity in
\eqref{eq:small-expectations}. Applying it to $\varphi^{-1}:Q\to P$
at $\varphi(x)$ gives the second, since $U(X_P)=L^2(Q)\ominus L^2(N)$
and $E_N\varphi(x)=E_N(x)$.

Composing the two expectations on $P$ gives
$E_PE_Q(x)=E_N(x)+c^2(x-E_N(x))$. This proves
\eqref{eq:small-compression} by density. Taking traces yields
\[
 \frac{\tau_1(e_Pe_Q)}{\tau_1(e_P)}
 =\frac{1+(d-1)c^2}{d}=\frac1{d-1}.
\]
Since $\tau_1(e_P)=\tau_1(e_Q)$, the remaining assertions follow from
Corollary~\ref{cor:overlap} and Theorem~\ref{thm:main}.
\end{proof}

\begin{corollary}
\label{cor:L2-contraction}
Under the hypotheses of Proposition~\ref{prop:small-basis},
for every $x\in P$ one has
\[
 \|E_Q(x)-E_N(x)\|_2
 =\frac{1}{d-1}\|x-E_N(x)\|_2.
 \]
In particular, if $E_N(x)=0$, then
\[
 \|E_Q(x)\|_2=\frac{1}{d-1}\|x\|_2.
\]
\end{corollary}

\begin{proof}
By Proposition~\ref{prop:small-basis},
\[
 E_Q(x)-E_N(x)
 =-\frac{1}{d-1}\,
   \varphi(x-E_N(x)).
\]
Since $\varphi$ preserves the normalized trace,
it is an $L^2$-isometry. Taking $L^2$-norms
gives the assertion.
\end{proof}

\begin{proof}[Proof of Theorem~\ref{thm:small}]
If the expectations commute, their product is the orthogonal projection
onto $L^2(P)\cap L^2(Q)=L^2(P\cap Q)$. The inclusions
$P\cap Q\subseteq P$ and $P\cap Q\subseteq Q$ are irreducible
since $N'\cap M=\C\one$. Lemma~\ref{lem:commuting-reduction} and
\cite[Corollary~4.6]{PP} give \eqref{eq:firstbranch}. Both indices
over $P\cap Q$ are less than four by multiplicativity, so the
assertion follows from Jones's index theorem \cite{Jones}.

Suppose now that the expectations do not commute. Neither factor
contains the other. If $N\subsetneq P\cap Q$, then
\[
 [P:N]=[P:P\cap Q]\,[P\cap Q:N]\geq 2\cdot2=4,
\]
since every proper subfactor has index at least two. Thus $P\cap Q=N$.

The quadrilateral with bottom $N$ and top $P\vee Q$ is irreducible
and has finite index. Its expectations are the restrictions of
$E_P$ and $E_Q$ and still fail to commute, since both expectations
factor through $E_{P\vee Q}$. By the proof of
\cite[Theorem~4.1.3]{Grossman}, the lower inclusions are
$2$-supertransitive. By \cite[Lemma~4.1.2]{Grossman}, $L^2(P)$
and $L^2(Q)$ are equivalent as $N$--$N$ bimodules, so
$[P:N]=[Q:N]=d$. Grossman's angle theorem
\cite[Theorem~4.1.3 and Corollary~5.2.5]{Grossman} gives
\[
 \cos\Theta=\frac{1}{d-1},\qquad
 d=4\cos^2\!\left(\frac{\pi}{2k}\right)
 \quad\text{for some integer }k\geq3,
\]
where $\Theta$ is the unique nontrivial Sano--Watatani angle.

The compression $e_Pe_Qe_P$ acts on the irreducible bimodule
$L^2(P)\ominus L^2(N)$ as the scalar $\cos^2\Theta$. Since it
fixes $L^2(N)$ and vanishes on $L^2(P)^\perp$, we obtain on $L^2(M)$
\[
                 e_Pe_Qe_P=e_N+(d-1)^{-2}(e_P-e_N).
\]
Taking the normalized trace in $\langle M,e_N\rangle$ and using
$\tau_1(e_P)=\tau_1(e_Q)=d\tau_1(e_N)$ gives
\[
 \frac{\tau_1(e_Pe_Q)}{\tau_1(e_P)}
 =\frac{1+(d-1)^{-1}}{d}=\frac{1}{d-1}.
\]
Corollary~\ref{cor:overlap} proves \eqref{eq:secondbranch} for
both $H$ and $h$. For every $k\geq3$ the Goodman--de la Harpe--Jones
construction for $D_{k+1}$ at the trivalent vertex realizes
the corresponding noncommuting quadrilateral
\cite[Example~4.1.4 and Corollary~5.2.5]{Grossman}.
\end{proof}

\begin{corollary}\label{cor:small-angles}
Under the hypotheses of Theorem~\ref{thm:small}, suppose that
$P\cap Q$ is properly contained in both $P$ and $Q$.
Then $P\cap Q=N$. Put $\alpha=\alpha_M^N(P,Q)$.
If the expectations commute, then $\alpha=\pi/2$. Otherwise,
with $d=4\cos^2(\pi/(2k))$ as in \eqref{eq:secondbranch},
\[
 \cos\alpha=\frac{1}{(d-1)^2},\qquad
 H(P\mid Q)=H(Q\mid P)=-\tfrac12\log(\cos\alpha).
\]
\end{corollary}
\begin{proof}
The index argument in the proof of Theorem~\ref{thm:small} gives
$P\cap Q=N$. In the commuting case, \eqref{eq:firstbranch} and
\eqref{eq:angle-p} give $\cos\alpha=0$. Otherwise, substituting
\eqref{eq:secondbranch} in \eqref{eq:inverse-angle} gives
\[
 \cos\alpha=\frac{d/(d-1)-1}{d-1}=\frac{1}{(d-1)^2},
\]
which also gives the stated entropy identity.
\end{proof}

\begin{remark}
In the noncommuting case, Corollary~\ref{cor:small-angles} gives
$\cos\alpha=\cos^2\Theta$, where $\Theta$ is the Sano--Watatani
angle in the proof of Theorem~\ref{thm:small}. Moreover, $\Theta$
attains the upper bound of Grossman and Izumi~\cite{GI}. Their
equality criterion implies that the relative second-cohomology class
is trivial, so there is an isomorphism from $P$ onto $Q$ fixing $N$ pointwise.
Thus Proposition~\ref{prop:small-basis} and
Corollary~\ref{cor:L2-contraction} apply.
\end{remark}

For a subset $S\subseteq\mathbb R$, we denote by
$\operatorname{Acc}(S)$ the set of its accumulation points, that is,
\[
 \operatorname{Acc}(S)
 =\left\{x\in\mathbb R:
 \bigl((x-\varepsilon,x+\varepsilon)\setminus\{x\}\bigr)
 \cap S\ne\varnothing
 \text{ for every }\varepsilon>0\right\}.
\]

\begin{corollary}
\label{cor:small-values}
Let $\mathcal E_{<4}$ denote the set of all possible values of
$H(P\mid Q)$ as the inclusion $N\subset M$ and the intermediate
subfactors $P,Q$ vary subject to the hypotheses of
Theorem~\ref{thm:small}. Then
\begin{align*}
\mathcal E_{<4}
&=\left\{
\log\!\left(4\cos^2\frac{\pi}{r}\right)
:r\in\mathbb N,\ r\geq3
\right\}\\
&\quad\cup
\left\{
\log\!\left(4\cos^2\frac{\pi}{2k}-1\right)
:k\in\mathbb N,\ k\geq3
\right\}.
\end{align*}
Moreover,
\begin{align*}
 \operatorname{Acc}(\mathcal E_{<4})
 &=\{\log 3,\log 4\},\\
 \operatorname{Acc}(\mathcal E_{<4})\cap\mathcal E_{<4}
 &=\{\log 3\},\\
 \overline{\mathcal E_{<4}}
 &=\mathcal E_{<4}\cup\{\log 4\}.
\end{align*}
The same assertions hold for the restricted entropy $h$.
\end{corollary}

\begin{proof}
Put
\[
 a_r=\log\!\left(4\cos^2\frac{\pi}{r}\right)
 \quad(r\geq3),\qquad
 b_k=\log\!\left(4\cos^2\frac{\pi}{2k}-1\right)
 \quad(k\geq3).
\]
By Theorem~\ref{thm:small},
\[
 \mathcal E_{<4}
 \subseteq \{a_r:r\geq3\}\cup\{b_k:k\geq3\}.
\]
We first establish the reverse inclusion.

Fix an integer $r\geq4$. By Jones's index theorem and the
Temperley--Lieb construction \cite{Jones}, there exists an
irreducible inclusion $A\subset B$ of $\mathrm{II}_1$ factors
with separable preduals such that
\[
 [B:A]=4\cos^2\frac{\pi}{r}.
\]
Consider the intermediate subfactors
\[
 N=A\bar\otimes A,\qquad
 P=B\bar\otimes A,\qquad
 Q=A\bar\otimes B,\qquad
 M=B\bar\otimes B.
\]
The inclusion $N\subset M$ is irreducible, since
\[
 N'\cap M
 =(A'\cap B)\bar\otimes(A'\cap B)
 =\mathbb C\one.
\]
Moreover,
\[
 [M:N]=[B:A]^2,\qquad
 [P:N]=[Q:N]=[B:A]<4.
\]
Writing $E_A:B\to A$ for the trace-preserving conditional
expectation, we have
\[
 E_P=\operatorname{id}_B\otimes E_A,\qquad
 E_Q=E_A\otimes\operatorname{id}_B.
\]
Consequently,
\[
 E_PE_Q=E_QE_P=E_A\otimes E_A=E_N.
\]
In particular, $P\cap Q=N$. The commuting case of
Theorem~\ref{thm:small} therefore gives
\[
 H(P\mid Q)=\log[P:N]
 =\log\!\left(4\cos^2\frac{\pi}{r}\right)=a_r.
\]
The value $a_3=0$ is obtained by taking $P=Q$.

On the other hand, for every integer $k\geq3$, the
Goodman--de la Harpe--Jones construction associated with
$D_{k+1}$ at the trivalent vertex gives a noncommuting
irreducible quadrilateral with
\[
 [P:N]=[Q:N]=4\cos^2\frac{\pi}{2k}
\]
by \cite[Example~4.1.4 and Corollary~5.2.5]{Grossman}.
The noncommuting case of Theorem~\ref{thm:small} yields
\[
 H(P\mid Q)=H(Q\mid P)
 =\log\!\left(4\cos^2\frac{\pi}{2k}-1\right)=b_k.
\]
This proves that
\[
 \mathcal E_{<4}
 =\{a_r:r\geq3\}\cup\{b_k:k\geq3\}.
\]

Both sequences $(a_r)_{r\geq3}$ and $(b_k)_{k\geq3}$ are
strictly increasing, and
\[
 \lim_{r\to\infty}a_r=\log 4,\qquad
 \lim_{k\to\infty}b_k=\log 3.
\]
Hence
\[
 \{\log 3,\log 4\}
 \subseteq\operatorname{Acc}(\mathcal E_{<4}).
\]
Conversely, let $x\in\operatorname{Acc}(\mathcal E_{<4})$.
There exists a sequence of pairwise distinct elements of
$\mathcal E_{<4}$ converging to $x$. Infinitely many terms of
this sequence belong to at least one of the two families
$\{a_r:r\geq3\}$ and $\{b_k:k\geq3\}$. Passing to a subsequence,
we obtain either
\[
 x=\lim_{j\to\infty}a_{r_j}=\log 4
 \quad\text{or}\quad
 x=\lim_{j\to\infty}b_{k_j}=\log 3,
\]
where $r_j\to\infty$ or $k_j\to\infty$, respectively.
Thus
\[
 \operatorname{Acc}(\mathcal E_{<4})
 =\{\log 3,\log 4\}.
\]

Finally,
\[
 a_6=\log\!\left(4\cos^2\frac{\pi}{6}\right)=\log 3,
\]
whereas $a_r<\log 4$ and $b_k<\log 3$ for all admissible
$r$ and $k$. It follows that
\[
 \log 3\in\mathcal E_{<4},\qquad
 \log 4\notin\mathcal E_{<4}.
\]
The assertions concerning the accumulation points and the closure
now follow from
\[
 \overline{\mathcal E_{<4}}
 =\mathcal E_{<4}\cup\operatorname{Acc}(\mathcal E_{<4}).
\]
The corresponding assertions for $h$ follow from
Theorem~\ref{thm:main}.
\end{proof}
\begin{example}
Let $S_3$ act outerly on a $\mathrm{II}_1$ factor $S$ with separable predual, and take
\[
 N=S^{S_3},\qquad P=S^{\langle(12)\rangle},\qquad
 Q=S^{\langle(23)\rangle},\qquad M=S .
\]
These fixed-point algebras form a noncommuting quadrilateral
\cite{GI}. The common lower index is $6/2=3$, so the
entropy in either direction is $\log 2$. For the $D_5$ example at
the trivalent vertex, the common lower index is
$4\cos^2(\pi/8)=2+\sqrt2$. The common entropy is then
$\log(1+\sqrt2)$.
\end{example}
\section*{Acknowledgement} 
The author acknowledges the support of the INSPIRE Faculty Grant DST/INSPIRE/04/2019/002754 and  ANRF/ECRG/2024/002328/PMS. 

\section*{Acknowledgment of AI assistance}
OpenAI's ChatGPT was used for mathematical brainstorming, exploration and checking of intermediate arguments, literature searches, and assistance with the exposition and LaTeX preparation. Responsibility for the mathematical content rests with the author.

\end{document}